\documentclass[11pt,reqno,oneside,letterpaper]{amsart}
\ifdefined\pdfinfoomitdate\pdfinfoomitdate=1\fi
\ifdefined\pdftrailerid\pdftrailerid{}\fi
\usepackage[T1]{fontenc}
\usepackage{lmodern,array,booktabs,graphicx,tikz}
\usepackage[expansion=false]{microtype}
\usetikzlibrary{calc}
\usepackage[textwidth=140mm,textheight=212mm,headheight=14pt,headsep=20pt,footskip=30pt]{geometry}
\usepackage{etoolbox}
\usepackage[hidelinks,bookmarksnumbered,pdfdisplaydoctitle]{hyperref}
\usepackage{bookmark}
\hypersetup{pdftitle={Penny and matchstick thickness of complete graphs},
 pdfauthor={Kevin M. Boergens},
 pdfsubject={Clinking glasses, exact covering numbers for all sufficiently large orders and bounds for smaller orders},
 pdfkeywords={complete graphs, penny graphs, matchstick graphs, contact graphs, graph thickness}}
\usepackage{needspace,float}
\newtheoremstyle{roomy}{16pt plus 4pt minus 3pt}{14pt plus 4pt minus 3pt}{\itshape}{}{\bfseries}{.}{ }{}
\theoremstyle{roomy}
\newtheorem{theorem}{Theorem}
\newcommand{\ceil}[1]{\left\lceil #1\right\rceil}
\newcommand{\floor}[1]{\left\lfloor #1\right\rfloor}

\newcommand{\tmatch}{\theta_{\rm match}}
\newcommand{\tpenny}{\theta_{\rm penny}}
\newcommand{\cutoff}{2^{2^{41}}}
\newcommand{\draftbreak}{}
\newcommand{\appendixref}[1]{\hyperref[sec:appendices]{Appendix~#1}}
\newcommand{\proofref}{\par\smallskip\noindent\emph{Where proved.}\enspace}
\newcommand{\proofidea}{\par\smallskip\noindent\emph{Idea of the proof.}\enspace}
\newcommand{\roomydisplays}{%
  \setlength{\abovedisplayskip}{16pt plus 4pt minus 4pt}%
  \setlength{\belowdisplayskip}{16pt plus 4pt minus 4pt}%
  \setlength{\abovedisplayshortskip}{12pt plus 3pt minus 3pt}%
  \setlength{\belowdisplayshortskip}{14pt plus 3pt minus 3pt}}
\appto\normalsize{\roomydisplays}
\AtBeginDocument{\normalsize}
\makeatletter
\renewcommand\section{\@startsection{section}{1}\z@{1.9\linespacing\@plus\linespacing}{.9\linespacing}{\normalfont\scshape\centering}}
\renewcommand\subsection{\@startsection{subsection}{2}\z@{1.15\linespacing\@plus.7\linespacing}{-.5em}{\normalfont\bfseries}}
\makeatother
\definecolor{champagne}{HTML}{FCE9BD}
\definecolor{rose}{HTML}{F1AE86}
\definecolor{sleeve1}{HTML}{B4604F}
\definecolor{sleeve2}{HTML}{777981}
\definecolor{sleeve3}{HTML}{9C6679}
\definecolor{sleeve4}{HTML}{37302B}
\definecolor{sleeve5}{HTML}{66704A}
\definecolor{sleeve6}{HTML}{DED3C6}
\definecolor{sleeve7}{HTML}{575352}
\def\toastsites{1/0/0,2/1/-1,3/1/0,4/0/1,5/-1/1,6/-1/0,7/0/-1}
\def\toastpairs{1/2,1/3,1/4,1/5,1/6,1/7,2/3,3/4,4/5,5/6,6/7,7/2}
\newcommand{\toastcoords}{%
  \foreach \k/\x/\y in \toastsites
    \coordinate (c\k) at ({\x+.5*(\y)},{.86602540378*(\y)});}
\newcommand{\toastfigure}{%
  \begin{minipage}[c]{.42\linewidth}\centering
    \includegraphics[width=\linewidth]{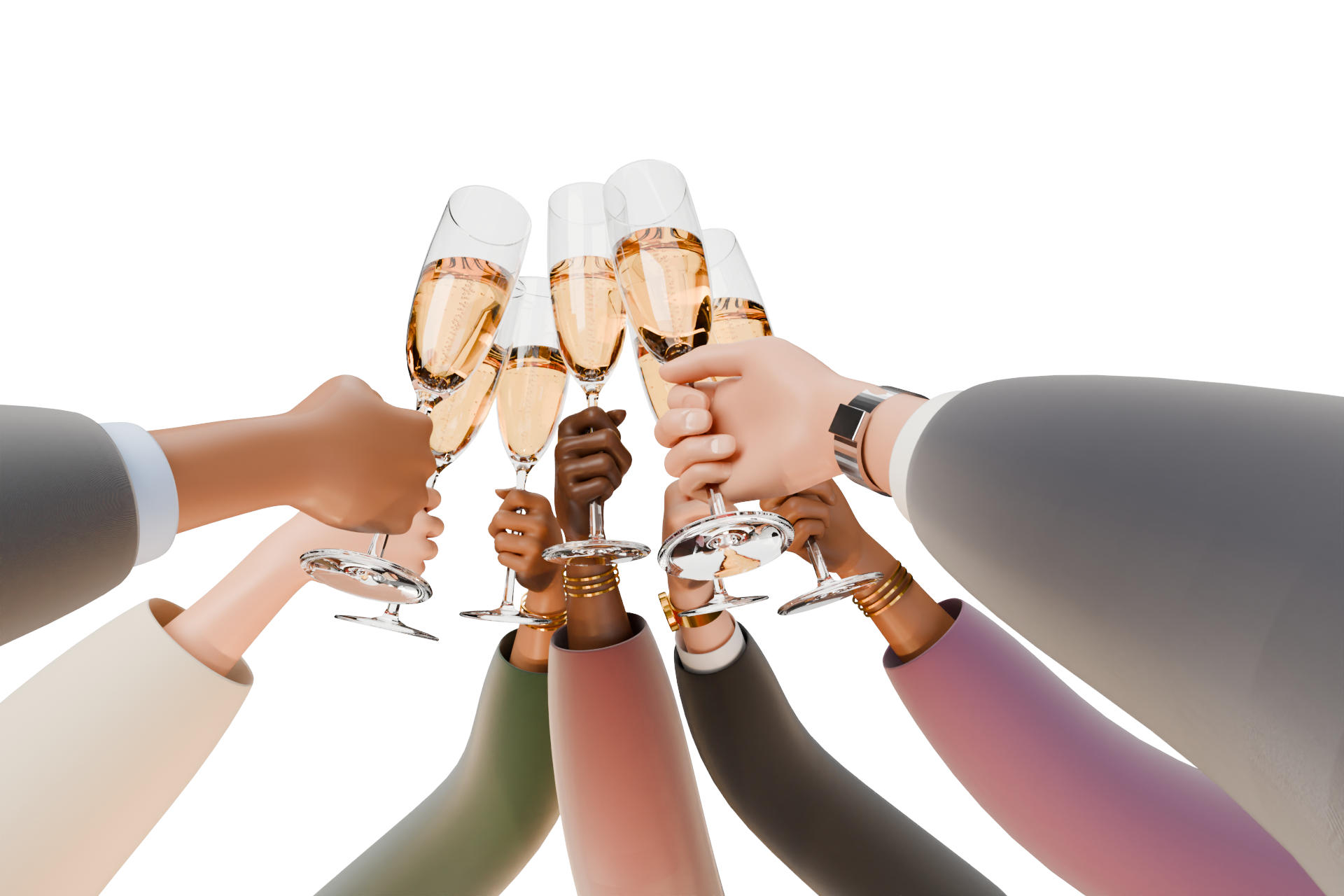}
  \end{minipage}\hfill
  \begin{minipage}[c]{.27\linewidth}\centering
    \begin{tikzpicture}[scale=1.22,font=\small]
    \toastcoords
    \foreach \k/\x/\y in \toastsites {
      \ifnum\k=6\def\digit{black}\else\def\digit{white}\fi
      \filldraw[fill=sleeve\k,line width=.52pt] (c\k) circle[radius=.5]
          node[inner sep=0pt,text=\digit] {\k};
    }
    \end{tikzpicture}
  \end{minipage}\hfill
  \begin{minipage}[c]{.265\linewidth}\centering
    \begin{tikzpicture}[scale=1.47,font=\small]
    \toastcoords
    \foreach \a/\b in \toastpairs \draw[line width=.69pt] (c\a)--(c\b);
    \foreach \k/\x/\y in \toastsites {
      \ifnum\k=6\def\digit{black}\else\def\digit{white}\fi
      \node[circle,inner sep=0pt,minimum size=5.1mm,fill=sleeve\k,text=\digit,
            draw=black,line width=.54pt] at (c\k) {\k};
    }
    \end{tikzpicture}
  \end{minipage}}

\colorlet{metal}{black!9}
\newcommand{\penny}[4]{%
  \coordinate (c#1) at ({#2+.5*(#3)},{.86602540378*(#3)});
  \filldraw[fill=#4,draw=black,line width=.45pt] (c#1) circle[radius=.5];
  \node[inner sep=0pt] at (c#1) {#1};}
\newcommand{\seven}[4]{%
  \begin{minipage}[b]{.295\linewidth}\centering
    \begin{tikzpicture}[scale=1.25,font=\normalsize]
      \foreach \labelno/\x/\y in {#2}{
        \ifnum\x=0\ifnum\y=0\def\shadeval{rose}\else\def\shadeval{champagne}\fi
        \else\def\shadeval{champagne}\fi
        \penny{\labelno}{\x}{\y}{\shadeval}}
      \foreach \a/\b in {#3}
        {\fill[black] ($(c\a)!.5!(c\b)$) circle[radius=2.35pt];}
    \end{tikzpicture}\par\smallskip
    {\small Round #1 (\(#4\) new pairs)\par}
  \end{minipage}}

\title[Penny and matchstick thickness of complete graphs]{Penny and matchstick thickness of complete graphs}
\author{Kevin M. Boergens}
\address{Departments of Biological Sciences and Physics, University of Illinois Chicago}
\email{boergens@uic.edu}
\date{}
\thanks{Independent review pending.}

\begin{document}
\begin{abstract}
\tolerance=3000 \emergencystretch=3em
For every \(n\ge\cutoff\) we prove that the penny and matchstick
thicknesses of \(K_n\) both equal the counting bound
\(B(n)=\ceil{\binom n2/E(n)}\), where \(E(n)=3n-\ceil{\sqrt{12n-3}}\)
is the largest number of edges of such a graph on \(n\) vertices.
The bound is attained on the triangular lattice, even when every
graph is a relabelling of one fixed hexagonal spiral of \(n\) pennies,
and this is formalised in Lean. At \(n=18\) the bound fails for penny
graphs and hence for this spiral, so the least order \(N_0\) from which
the spiral always attains it satisfies \(19\le N_0\le\cutoff\). At every \(n\ge2\) the spiral
exceeds \(B(n)\) by at most \(\floor{\sqrt n}\), and by at most one
for \(n\le61\).
\end{abstract}
\maketitle

\section{Introduction}\label{sec:intro}

Our question arose over a toast. How many times must a merry company
of \(n\) friends raise their glasses together for every pair to clink
at least once?

In each round the circular rims lie in one horizontal plane. All pairs
touching at the same instant count. The friends may rearrange their
glasses between rounds.

\begin{figure}[ht]
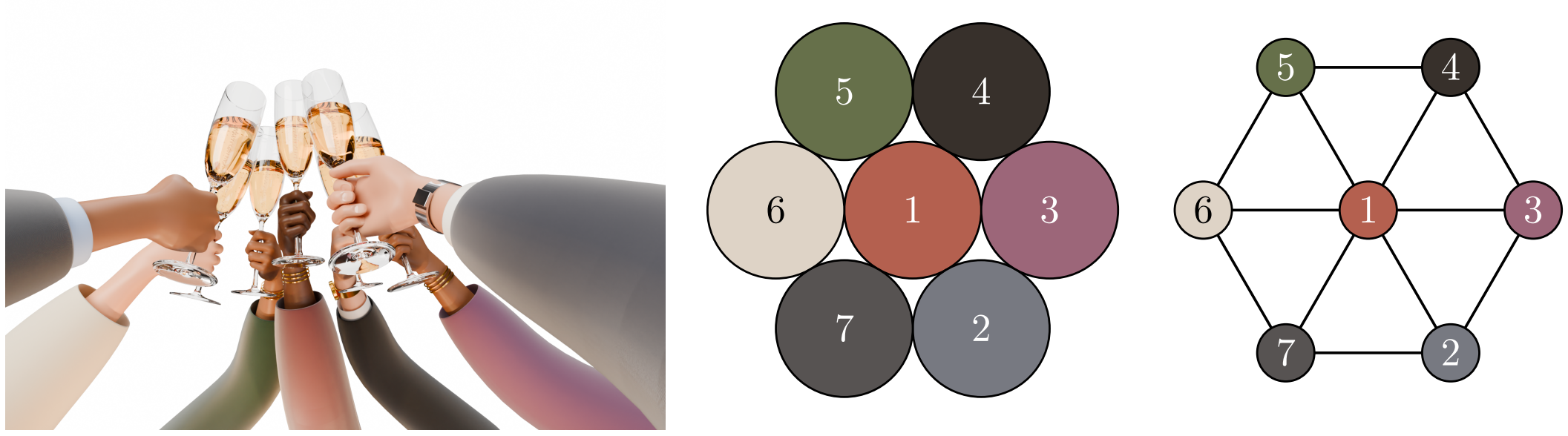

\centering
\toastfigure
\caption{A toast among seven friends. Held level and pushed together, seven
glasses form the arrangement in the middle, seen from above. The graph on the
right records the twelve clinks. Every friend has the colour of their sleeve.}
\label{fig:toast}
\end{figure}

\subsection{Penny graphs}
A \emph{penny graph} is the contact graph of discs of diameter one with
disjoint interiors. In our case the friends are vertices and the clinks
are edges. The \emph{penny thickness} \(\tpenny(n)\) is the least
number of penny graphs on the same \(n\) labels whose union is \(K_n\).

Without the geometry this is the classical \emph{thickness} of \(K_n\):
the least number of planar graphs whose union is \(K_n\). It equals
\(\floor{(n+7)/6}\) for \(n\ne9,10\)~\cite{ag}. Every penny graph is
planar, so the penny thickness is at least as large.

\subsection{Matchstick graphs}
The right-hand drawing in Figure~\ref{fig:toast} suggests a
related problem. A \emph{matchstick graph} admits a drawing in the
plane with straight edges of length one meeting only at common
endpoints. The corresponding minimum is the \emph{matchstick
thickness} \(\tmatch(n)\).

Joining the centres of touching pennies gives a matchstick drawing.
Each penny has at most six neighbours, since consecutive edges at
its centre make angles of at least \(60^\circ\). Matchsticks can
meet at arbitrarily small angles, so there is no such degree bound.

Does this freedom allow more edges? In 1974 Harborth~\cite{harborth}
determined the maximum for penny graphs. The same problem proved
considerably harder for matchstick graphs. Only in 2022 did
Lavoll\'ee and Swanepoel~\cite{ls} show that the two maxima coincide.
For \(n\) vertices the common value is
\[
 E(n)=3n-\ceil{\sqrt{12n-3}}.
\]

\draftbreak
\section{Main results}\label{sec:results}

Each of the \(\binom n2\) pairs must meet in some round. Since a round
has at most \(E(n)\) edges, the number of rounds is at least
\[
 B(n)=\ceil{\frac{\binom n2}{E(n)}}.
\]
This is the \emph{counting bound}.

Starting with one penny, add hexagonal rings of \(6,12,18,\ldots\)
pennies. Traverse each ring counterclockwise, starting one step
past the lower left corner, and stop after \(n\) pennies.
Figure~\ref{fig:toast} numbers the first seven. This spiral has exactly
\(E(n)\) contacts. Let \(s(n)\) be the least number
of rounds when the pennies lie on these \(n\) sites in every round and
only the friends change places. Such a round is a penny graph, and
every penny graph is a matchstick graph. Allowing fewer arrangements
can only cost rounds, so
\begin{equation}\label{eq:count}
 B(n)\le\tmatch(n)\le\tpenny(n)\le s(n)\qquad(n\ge2).
\end{equation}
Expanding the quotient gives
\[
 B(n)=\frac n6+\frac{\sqrt n}{3\sqrt3}+O(1).
\]
Compared with the planar thickness, pennies
therefore cost at least a term of order \(\sqrt n\), and by
Theorem~\ref{thm:additive} no more than that order.

For the seven friends in Figure~\ref{fig:toast}, \(B(7)=\ceil{21/12}=2\),
yet three rounds are necessary even for matchstick graphs. The bound
also fails at \(8\) and \(13\) (\appendixref{3}), and at \(18\) for
the spiral and for penny graphs (\appendixref{4}). Our first result shows
that there are only finitely many such exceptions.

\needspace{11\baselineskip}
\begin{theorem}[Eventual optimality]\label{thm:optimal}
For every \(n\ge\cutoff\),
\[
 \tmatch(n)=\tpenny(n)=s(n)=B(n).
\]
Hence there is a least \(N_0\) such that \(s(n)=B(n)\) for all
\(n\ge N_0\), and
\[
 19\le N_0\le\cutoff.
\]
\end{theorem}
\proofidea
Choose the last round first: mark any
\(\ell=\binom n2-(B(n)-1)E(n)\) contacts of one spiral, and look for
\(B(n)-1\) other rounds in which every unmarked pair meets exactly once.
Seat the border sites of these rounds so that every friend will have the
right total number of contacts, then cut the interiors into small tiles,
almost all of which can be filled without repeating a pair. The few pairs
still missing go into tiles held in reserve, and switches built in
beforehand, in which three friends exchange partners while all other
contacts stay the same, correct the remaining errors.
\proofref
\appendixref{1} is a formal proof that \(s(n)=B(n)\) for
\(n\ge\cutoff\), written in Lean~4 with Mathlib and using no axioms
beyond the three standard ones of Lean, together with a written account
that follows it step by step. The other two equalities follow
from~\eqref{eq:count}, whose left end is the published edge
bound~\cite{harborth,ls}. The lower end \(19\) is not part of the formal
proof. It comes from \(s(18)=5>4=B(18)\), a computer
search (\appendixref{4}). Penny graphs also need five
rounds at \(18\): a larger search over \(215\,489\) cases excludes four
rounds on the triangular lattice, and at this order four penny rounds
can be replaced by four lattice rounds. For matchstick
thickness we know no exception beyond \(n=13\), so its own threshold
could be smaller.

\needspace{9\baselineskip}
\begin{theorem}[Additive bound]\label{thm:additive}
For all \(n\ge2\),
\[
 s(n)\le B(n)+\floor{\sqrt n}.
\]
For \(2\le n\le61\), \(s(n)\le B(n)+1\).
\end{theorem}
\proofidea
If the friends are named by the residues of a suitable modulus, one
arrangement multiplied by about \(n/6\) suitable numbers would make every
pair meet exactly once, were it not for the border of the spiral; with the losses spread evenly, each friend misses
at most \(D\) partners, where \(D\) is of order \(\sqrt n\). The missing
pairs split into \(\ceil{D/2}\) graphs made of chains and rings, and each
of these can be laid along the spiral in one round, up to a few pairs
that \(O(\log n)\) further rounds collect. For
\(n\ge1.92\cdot10^{10}\) the total stays below \(B(n)+\sqrt n\), and a
computer check settles the smaller orders with variants of this
construction or with explicit covers.
\proofref
\appendixref{2A} proves the square-root bound for \(n\ge19\).
\appendixref{2B} gives explicit covers for \(2\le n\le61\).

By~\eqref{eq:count} the same bounds hold for \(\tmatch\) and
\(\tpenny\).

\section{Outlook}\label{sec:outlook}
For all sufficiently large groups, counting pairs gives the exact
number of rounds, and the additional freedom of matchstick drawings
saves no round there. Between the few small orders that can be settled
by hand or by computer and the orders beyond \(\cutoff\), almost
everything is open.

\subsection{Do matchsticks ever save a round?}
Is \(\tmatch(n)<\tpenny(n)\) for some \(n\)? By
Theorem~\ref{thm:optimal} this can happen at finitely many \(n\) only.
The first place to look is \(n=18\), where penny graphs need five
rounds (\appendixref{4}) and we do not know whether four matchstick
rounds suffice.

\subsection{Does the fixed spiral ever cost a round?}
Is \(s(n)>\tpenny(n)\) for some \(n\)? Again this can happen only
finitely often. For \(n\le36\) the best covers we know use the same
number of rounds with and without the spiral. The first open case is
\(n=37\). Eight rounds on the triangular lattice cover \(K_{37}\)
(\appendixref{2B}), so
\(\tmatch(37)=\tpenny(37)=B(37)=8\), while the best cover by spirals
that we know has nine rounds.

\subsection{Where does the counting bound stop failing?}
It fails at \(n=7\), \(8\) and \(13\) for matchstick graphs, penny
graphs and the spiral alike, and at \(18\) for the spiral and for penny
graphs. Is \(18\) the last
exception for the spiral, so that \(N_0=19\)? The smallest undecided
orders are \(23\), \(28\) and \(29\): the answer is five or six rounds
at \(23\), and six or seven at \(28\) and at \(29\).

\subsection{The tight orders}
A cover by \(B(n)\) rounds can waste at most
\(B(n)E(n)-\binom n2\) contacts. At the four known exceptions this
number is at most three. Only eight orders have that property,
\[
 n=2,\ 3,\ 6,\ 7,\ 8,\ 13,\ 18,\ 29
\]
as a short calculation shows, and at \(2\), \(3\) and \(6\) the bound
is attained all the same. That leaves \(29\). Is it an exception? And
does the counting bound hold whenever more than three contacts are to
spare?

\subsection{Does one extra round always suffice?}
Theorem~\ref{thm:additive} allows \(\floor{\sqrt n}\) extra rounds,
but we know no \(n\) at which more than one is needed. The first open
case is \(n=62\), where \(B(62)=12\) and our construction uses fourteen
rounds. Do thirteen suffice? Is \(s(n)-B(n)\) bounded?

\subsection{A threshold within reach}
The number \(\cutoff\) comes from our proof, not from the problem. Is
there a proof of Theorem~\ref{thm:optimal} whose threshold is small
enough for the orders below it to be checked one by one?

\section*{Supplementary material}\label{sec:appendices}
The appendices follow after the references. Table~\ref{tab:appendices} says
what each one is. The Lean source files, the programs and their data are
ancillary files of the arXiv version.

\begin{table}[H]
\caption{The appendices.}\label{tab:appendices}
\centering
\begin{tabular}{@{}l@{\hspace{1.2em}}>{\raggedright\arraybackslash}p{.9\linewidth}@{}}
\toprule
1 & \emph{Formal proof of eventual optimality.} The Lean source files,
which prove \(s(n)=B(n)\) for \(n\ge\cutoff\), and a written account that
follows them.\\
2A & \emph{The square-root bound.} The proof, partly by computer, that
\({s(n)\le B(n)+\floor{\sqrt n}}\) for \({n\ge19}\).\\
2B & \emph{Explicit covers.} Covers by spirals for all sixty orders
\({2\le n\le61}\), and the cover of \(K_{37}\) by eight rounds on the
triangular lattice.\\
3 & \emph{Seven, eight and thirteen friends.} The proof that the counting
bound fails at these orders, even for matchstick graphs.\\
4 & \emph{Eighteen friends.} The computer searches which show that four
rounds do not suffice for the spiral or for penny graphs, with their
records.\\
\bottomrule
\end{tabular}
\end{table}

\section*{Acknowledgements}
The question is the author's. Three AI systems contributed to this work,
which began in December 2025. Claude (Anthropic) wrote the first
programs, which settled the case of thirteen friends and found covers for
seventeen and nineteen. It later showed by computer that the spiral needs
five rounds at order \(18\), wrote the account of the formal proof,
checked parts of the results and revised the text. ChatGPT (OpenAI, used
through Codex) worked out the proofs of both theorems, wrote the Lean
development, constructed most of the covers and drafted the article.
Gemini (Google) carried out the lattice search at order \(18\) and found
the cover at order \(37\). Claude and Gemini made the picture of the toast
in Figure~\ref{fig:toast}.

\end{document}